\documentclass[11pt,a4paper]{article}
\usepackage[margin=26mm]{geometry}
\usepackage[T1]{fontenc}
\usepackage{lmodern,amsmath,amssymb,amsthm}
\usepackage{microtype,fancyhdr,xcolor,needspace}
\definecolor{refred}{HTML}{C52736}
\definecolor{citegreen}{HTML}{00824B}
\usepackage[colorlinks,linktoc=page,hyperfootnotes=false,pdflinkmargin=0pt,
  linkcolor=refred,citecolor=citegreen,urlcolor=black]{hyperref}
\newtheorem{theorem}{Theorem}[section]
\newtheorem{lemma}[theorem]{Lemma}
\newtheorem{proposition}[theorem]{Proposition}
\newtheorem{corollary}[theorem]{Corollary}
\newtheorem*{threesubgroup}{Three subgroup lemma}
\theoremstyle{definition}
\newtheorem{definition}[theorem]{Definition}

\newcommand{\cl}{\operatorname{cl}}
\newcommand{\op}{\trianglelefteq_{\mathrm o}}
\newcommand{\cg}[1]{\overline{\langle #1\rangle}}
\AddToHook{env/theorem/begin}{\samepage}
\AddToHook{env/lemma/begin}{\samepage}
\AddToHook{env/threesubgroup/begin}{\samepage}
\AddToHook{env/proposition/begin}{\samepage}
\AddToHook{env/corollary/begin}{\samepage}
\AddToHook{env/definition/begin}{\samepage}
\AddToHook{env/example/begin}{\samepage}

\hypersetup{pdftitle={Finite exponent for torsion profinite groups},
 pdfauthor={Dekui Peng and Jiang Yang},bookmarksnumbered=true,bookmarksdepth=2,
 bookmarksopen=true,bookmarksopenlevel=1}
\title{Finite exponent for torsion profinite groups}
\author{Dekui Peng\thanks{Institute of Mathematics, Nanjing Normal University,
Nanjing 210024, China. \texttt{pengdk10@lzu.edu.cn}.}
\quad and\quad Jiang Yang\thanks{Corresponding author. School of Mathematical
Sciences, Guangxi Minzu University, Nanning 530006, China.
\texttt{yangjiangdy@126.com}.}}
\date{}
\begin{document}
\maketitle
\begin{abstract}
We prove that every torsion profinite group has finite exponent.
Consequently, a profinite group whose finite continuous quotients
contain elements of arbitrarily large order has an element of infinite
order. In the pro-$p$ case we use the Baire category theorem to
obtain word identities on products of cosets. We use the nilpotency
theorem of Hadjievangelou and Traustason for strong sandwich groups
to bound the lengths of commutator series arising from conjugation
on elementary abelian sections.
\end{abstract}

\par\normalsize
\begingroup\small\tableofcontents\endgroup

\section{Introduction and preliminaries}\label{sec:intro}

A group $G$ is called \emph{torsion}, or \emph{periodic}, if every element of $G$ has
finite order. The \emph{exponent} $\exp G$ is the least positive
integer $e$ such that $x^e=1$ for all $x\in G$. If no such integer
exists, we write $\exp G=\infty$. A group of finite exponent is
also called \emph{bounded}. Since \emph{bounded} has different meanings
in different areas of group theory, we use \emph{finite exponent}
throughout.

We ask whether every torsion compact group $G$ has finite exponent.
Equivalently, must the orders of the elements of $G$ be bounded?
An upper bound $n$ on these orders implies that $\exp G$ divides $n!$.
All compact groups in this paper are Hausdorff.

According to Vannacci \cite[Question~6.1 and footnote~1]{Vannacci},
who cites a personal communication from George Willis, Kaplansky was
already considering this question in 1949. Iltis \cite[p.~1509]{Iltis}
posed it in print in 1968, in connection with the representation
theory of compact groups. It was subsequently recorded by Hewitt and
Ross \cite[(28.23)(b)]{HR}. McMullen \cite[Questions~1 and~2]{McMullen}
listed it together with the question of local finiteness.
Further formulations appear in Comfort \cite[Question~3B.2, Problem~507]{Comfort},
in Ribes and Zalesskii \cite[Open Question~4.8.5b]{RZ} and in
Wilson's contribution to the Kourovka Notebook \cite[Problem~20.116]{KN}.

A \emph{profinite group} is an inverse limit of finite discrete
groups. For a compact group, being profinite, being totally
disconnected and being zero-dimensional are equivalent. For a fixed
prime $p$, a \emph{pro-$p$ group} is an inverse limit of finite
$p$-groups. By a theorem of Iltis \cite[Theorem~4.5]{Iltis}, every
torsion compact group is zero-dimensional and hence profinite.
See also Hewitt and Ross \cite[Theorem~28.20]{HR}.

In this paper, we prove the following.
\begin{theorem}\label{th:main}
Every torsion profinite group has finite exponent.
\end{theorem}

As noted, torsion compact groups are profinite. So we have
\begin{corollary}\label{co:compact}
Every torsion compact group has finite exponent. 
\end{corollary}

\medskip
\noindent\pdfbookmark[2]{Notation and conventions}{notation}%
\textbf{Notation and conventions.}
We take $\mathbb N=\{1,2,\ldots\}$ and write $|x|$ for the order of
an element $x$ and $\mathbb{Z}(n)$ for the cyclic group of order $n$.
We write $U\op G$ when $U$ is an open normal subgroup of $G$.
An open subgroup of a compact group is
closed and has finite index, since its cosets form an open cover.
Conversely, a closed subgroup of finite index is open, since its
complement is a finite union of closed cosets.

In a profinite group the open normal subgroups form a neighbourhood
base at $1$. Hence $\overline X=\bigcap_{U\op G} XU$ for every subset
$X$ of $G$. In particular, closed subgroups are determined by their
images in the finite continuous quotients. We use the quotient
topology on quotients by closed normal subgroups. Closed subgroups
and continuous quotients of pro-$p$ groups are again pro-$p$ groups.
Every finite subgroup $D$ of a pro-$p$ group $G$ is a $p$-group.
Indeed, for each $x\in D\setminus\{1\}$ choose an open normal
subgroup of $G$ missing $x$. Their intersection $O$ is open and
$D\cap O=1$, so $D$ embeds in the finite $p$-group $G/O$.

We write $\langle X\rangle$ for the abstract subgroup generated by
$X\subseteq G$ and $\cg{X}$ for the closed subgroup it generates
when $G$ is a topological group. We say that $X$ generates $G$
topologically if $\cg{X}=G$.

For a tuple or sequence $\mathbf x=(x_i)_{i\in J}$, we call $x_i$
the \emph{entry} of $\mathbf x$ at $i$. We say that $\mathbf x$
and $\mathbf y=(y_i)_{i\in J}$ \emph{agree at $i$} if $x_i=y_i$.

For $x,g\in G$ put $x^g=g^{-1}xg$, and for $X,H\subseteq G$ put
$X^H=\{x^h:x\in X,\ h\in H\}$. We write $x^H$ for $\{x\}^H$
and $X^g$ for $X^{\{g\}}$.
Thus $\langle X^G\rangle$ and $\cg{X^G}$ are the abstract and closed
normal closures of $X$ in $G$, respectively.

For $x,y\in G$ put $[x,y]=x^{-1}y^{-1}xy$, and for $A,B\subseteq G$
put $[A,B]=\langle[a,b]:a\in A,\ b\in B\rangle$. We write $[A,x]$
for $[A,\{x\}]$ and $[x,B]$ for $[\{x\},B]$. All iterated commutators
are left-normed. For elements or subsets $X,Y$ of $G$ we put
$[X,{}_0Y]=X$ and $[X,{}_{i+1}Y]=[[X,{}_iY],Y]$ for $i\ge0$.

The $j$th
\emph{term} $\gamma_j(G)$ of the abstract lower central series
of $G$ is defined by $\gamma_1(G)=G$ and
$\gamma_{j+1}(G)=[\gamma_j(G),G]$. For a nilpotent group $G$,
its nilpotency class $\cl G$ is the least $c\ge0$ such that
$\gamma_{c+1}(G)=1$.

A \emph{section} of $G$ is a quotient $H/K$ with $K\trianglelefteq H\le G$.
An \emph{elementary abelian $p$-group} is an abelian group in which
$x^p=1$ for every $x$.
All group actions on groups are by automorphisms. For a right action
of a group $L$ on a group $V$ we use
$v^{xy}=(v^x)^y$ and compute commutators in the semidirect product,
so that $[v,x]=v^{-1}v^x$.
The subgroup $C_L(V)$, which is called the \emph{centralizer} of $V$ in $L$, consists of the elements of $L$ fixing $V$
pointwise. This centralizer is also known as the \emph{kernel} of the action.
The centre of $G$ is denoted by $Z(G)$. 

\medskip
\noindent
We record two elementary divisibility properties of exponents.

\begin{lemma}\label{le:exponent}
Let $N\trianglelefteq G$ with $\exp N=a<\infty$. If $\exp(G/N)$
is finite, then
\[
                        \exp G\mid a\exp(G/N).
\]
If $H\le G$ has finite exponent, then $\exp(NH)\mid a\exp H$.
\end{lemma}
\begin{proof}
Let $\pi\colon G\to G/N$ be the quotient map. Suppose first that
$b=\exp(G/N)<\infty$. For every $x\in G$ we have
$\pi(x^b)=\pi(x)^b=1$. Thus $x^b\in N$, so $x^{ab}=(x^b)^a=1$
since $\exp N=a$. It follows that $\exp G\mid ab$.

Now let $H\le G$ have finite exponent. Since $NH/N=\pi(H)$ is a
homomorphic image of $H$, its exponent divides $\exp H$. Applying
the first assertion to $N\trianglelefteq NH$, we obtain
$\exp(NH)\mid a\exp(NH/N)$ and hence $\exp(NH)\mid a\exp H$.
\end{proof}

Braconnier \cite[Ch.~III, \S 2, Theorem~1]{Braconnier} proved that
every torsion compact abelian group is topologically isomorphic to
a Cartesian product of finite cyclic groups of bounded orders. See
also \cite[(25.9)]{HR1}. The exponent bound has a direct proof.
For such a group $G$ and each $n\ge1$, put
\[
                    G[n]=\{x\in G:x^n=1\}.
\]
These sets are subgroups by commutativity, are closed by continuity
of the power maps and cover $G$ since every element has finite order. By the
Baire category theorem some $G[n]$ has nonempty interior in $G$.
A subgroup with nonempty interior is open, so $d=[G:G[n]]$ is
finite by compactness.
Lagrange's theorem in $G/G[n]$ gives $x^d\in G[n]$ and hence
$x^{dn}=1$ for every $x\in G$. For a soluble torsion profinite
group, each factor of its closed derived series is a compact abelian
torsion group. Induction on the length of the series using
Lemma~\ref{le:exponent} proves finite exponent in this case
\cite[Corollary to Proposition~1]{McMullen}.

For a general torsion profinite group $G$, the sets $G[n]$ still
form a countable closed cover, but need not be subgroups. By the
Baire category theorem some $G[m]$ has nonempty interior. Since
cosets of open normal subgroups form a base for the topology of $G$,
there exist $H\op G$ and $y\in G$ with $yH\subseteq G[m]$.
Since $Hy=yH$, we have $(hy)^m=1$ for all $h\in H$. In particular,
$y^m=1$, so the automorphism $\alpha(h)=yhy^{-1}=h^{y^{-1}}$ of $H$
satisfies $\alpha^m=\mathrm{id}_H$. Moving each $y$ to the right
in $(hy)^m$ by the rule $yh=\alpha(h)y$ implies
\[
 N_{\alpha,m}(h):=h\alpha(h)\cdots\alpha^{m-1}(h)
                 =(hy)^m y^{-m}=1\qquad\text{for all }h\in H.
\]
We call the equation $N_{\alpha,m}(h)=1$ for all $h\in H$ a
\emph{norm identity of length $m$}. The length counts the factors
in the product and may exceed the order of $\alpha$.
The coset identity alone does not imply that $H$ has finite exponent.
For example, in $\mathbb Z_2\rtimes\langle y\rangle$, where $y$ is
an involution acting by inversion on the additive group of $2$-adic
integers, every element of $y\mathbb Z_2$ has order two, while
$\mathbb Z_2$ is torsion-free.

Khukhro \cite{KhukhroRemark} proved that a torsion compact group has
finite exponent if it contains a nonempty open set of elements of the
same prime order. For a norm identity of composite length, the length
and the number of generators need not bound the nilpotency class.
In fact, Khukhro \cite[\S 3, p.~395, (19)]{KhukhroOperators}
exhibited two-generator finite $2$-groups of unbounded nilpotency
class admitting a four-factor norm identity. In the wreath product
$\mathbb{Z}(2)\wr\mathbb{Z}(2^n)$, $n\ge2$, the involution $\alpha$
inverts the cyclic top group and sends the base coordinate indexed
by $j$ to the one indexed by $-j$. The images of $h$ and
$\alpha(h)$ modulo the base are inverse to one another. Hence
$h\alpha(h)$ lies in the elementary abelian base, and
\[
 N_{\alpha,4}(h)=h\alpha(h)\alpha^2(h)\alpha^3(h)
                =(h\alpha(h))^2=1 .
\]
To compute the nilpotency class, put $m=2^n$ and write
$\mathbb{Z}(2)\wr\mathbb{Z}(m)=B\rtimes\langle x\rangle$, where
$x$ cyclically permutes the $m$ factors of the base $B$.
Let $b$ generate one factor.
For $0\le j<m$, the support of $[b,{}_j x]$ is contained in the
first $j+1$ factors in cyclic order starting at $b$ and includes
the last of these. This follows by induction from
$[v,x]=v^{-1}v^x$. Thus $\gamma_m(\mathbb{Z}(2)\wr\mathbb{Z}(m))\ne1$.
On the other hand, $\gamma_2(\mathbb{Z}(2)\wr\mathbb{Z}(m))$ lies
in the kernel of the product map $B\to\mathbb{Z}(2)$, since the
shift preserves this map and the top group is cyclic. The kernel
has order $2^{m-1}$. Since the lower central series of a finite
$2$-group decreases strictly until it reaches $1$, the class is $m$.

In Lemma~\ref{le:centralizer} we combine the norm identity
with commutation relations that persist as the element defining the
automorphism varies in a coset. This gives a class bound for a
centralizer in a dense subgroup.

Other partial results impose conditions on subgroups or conjugacy
classes. A pro-$p$ group is a \emph{Cappitt group} if the closed
subgroup generated by all its nonnormal closed subgroups is proper.
Porto and Lima \cite[Theorem~A]{PortoLima} proved that a nonabelian
pro-$p$ Cappitt group has finite exponent when its torsion subgroup
is closed. This includes the torsion case. Acciarri and Shumyatsky
\cite[Lemma~2.3]{AS} obtained the exponent bound for torsion profinite
groups $G$ in which, for some fixed $n\ge1$, the conjugacy class of
$x^n$ in $G$ is finite for every $x\in G$.

Wilson \cite[Corollary~(ii)]{Wilson} reduced the finite
exponent problem for torsion compact groups to the case of torsion
pro-$p$ groups. See also Herfort \cite{Herfort,HerfortArithmetic}.

A group is \emph{locally finite} if every finitely generated abstract
subgroup is finite. We use the following theorem of Zel'manov \cite{Z}.

\begin{theorem}\label{th:zel}
Every torsion pro-$p$ group is locally finite.
\end{theorem}

Together with \cite[Corollary~(i)]{Wilson}, this answers
Platonov's question on the local finiteness of torsion compact
groups \cite[Archive, Problem~3.41]{KN}. By Wilson's reduction
and Theorem~\ref{th:zel}, Theorem~\ref{th:main} follows
from the next proposition.

\begin{proposition}\label{pr:pro-p}
For every prime $p$, a locally finite pro-$p$ group has finite exponent.
\end{proposition}

The proof of Proposition~\ref{pr:pro-p} is provided in Section \ref{sec:finish}.

Every topologically finitely generated torsion pro-$p$ group is
finite. Indeed, the abstract subgroup generated by a finite set of
topological generators is finite by Theorem~\ref{th:zel},
hence closed, and is dense by definition.

\begin{lemma}\label{le:orders}
For a prime $p$ and positive integers $b,c$, the orders of finite
$p$-groups generated by at most $b$ elements and of exponent dividing
$c$ are bounded by some $d=d(p,b,c)$.
\end{lemma}
\begin{proof}
Let $L$ be the free pro-$p$ group on $x_1,\ldots,x_b$ and put
$N=\cg{x^c:x\in L}$. Since the set of $c$th powers is invariant
under conjugation, $N$ is normal in $L$. The images of
$x_1,\ldots,x_b$ generate $L/N$ topologically, and $(xN)^c=N$
for every $x\in L$. As observed above, Theorem~\ref{th:zel}
now implies that $L/N$ is finite.

Let $P$ be a finite $p$-group as in the statement. Choose generators
$y_1,\ldots,y_b$ of $P$.
By the universal property of $L$, the assignment $x_i\mapsto y_i$
extends to a continuous epimorphism $\pi\colon L\to P$. For every
$x\in L$ we have $\pi(x^c)=\pi(x)^c=1$ since $\exp P\mid c$.
As $\ker\pi$ is closed, it contains $N$. Thus $\pi$ induces an
epimorphism $L/N\to P$, and we may take $d=|L/N|$.
\end{proof}

\medskip
\noindent\textbf{Outline of the proof of Proposition~\ref{pr:pro-p}.}
Suppose that a locally finite pro-$p$ group has infinite exponent.
We pass to a second-countable quotient $G$ of infinite exponent
in which every nontrivial closed normal subgroup has infinite
exponent. To obtain a contradiction, we seek an element $s$ of
order $p$ whose closed normal closure has finite exponent.

The difficulty is to control the orders of products of arbitrarily
many conjugates of $s$. In Section~\ref{sec:finish} we use the
Baire category theorem and Lemma~\ref{le:orders} to reduce the
problem to finding a uniform bound on $\exp S$ for certain finite
subgroups $K$ of $G$, where $S=\langle s^K\rangle$. Each $S$
can be generated by at most $d$ conjugates of $s$, with $d$
independent of $K$.

The actions of $G$ on a suitable family of elementary abelian
sections $V$ separate points of $G$ (Proposition~\ref{pr:separate}).
Since $[V,x^m]=[V,{}_m x]$ for every $x\in S$ and every power
$m$ of $p$, it suffices to bound the length of the series
$V_i=[V,{}_iS]$ in terms of $d$ alone.

To this end we use a generic sequence in $G$ to construct a word
in two variables whose values on a product of two cosets commute
pairwise and centralize their respective arguments. We take $s$
to be one of these values. Varying the arguments separately and
together yields the commutator estimates of Proposition~\ref{pr:gain}.
In Theorem~\ref{th:bound} we use these estimates and the theorem
of Hadjievangelou and Traustason on strong sandwich groups
\cite[Theorem~1.1]{HT} to obtain the required bound on the length
of the series.

\medskip
\noindent\textbf{Commutators and group actions.}

\begin{lemma}\label{le:comm}
Let $G$ be a group generated by a set $X$. For $j\ge1$, in the quotient $G/\gamma_{j+1}(G)$, the images
of the left-normed commutators $[x_1,\ldots,x_j]$ with $x_i\in X$
generate $\gamma_j(G)/\gamma_{j+1}(G)$. We take $[x_1]=x_1$.
\end{lemma}
\begin{proof}
For $j=1$ the assertion follows from $G=\langle X\rangle$.
Suppose that it holds for some $j\ge1$ and let
$\pi\colon G\to G/\gamma_{j+2}(G)$ be the quotient map.
Since $[\gamma_{j+1}(G),G]=\gamma_{j+2}(G)$, the subgroup
$\pi(\gamma_{j+1}(G))$ is central in $\pi(G)$. Thus for
$u,v\in\gamma_j(G)$ and $s,t\in G$ we have
\[
 \begin{aligned}
 \pi([uv,t])&=\pi([u,t]^v[v,t])=\pi([u,t])\pi([v,t]),\\
 \pi([u,st])&=\pi([u,t][u,s]^t)=\pi([u,s])\pi([u,t]).
 \end{aligned}
\]

Fix $t\in G$. By the first equality, $u\mapsto\pi([u,t])$ is a
homomorphism on $\gamma_j(G)$, and its kernel contains
$\gamma_{j+1}(G)$. By the induction hypothesis its image is
generated by the elements $\pi([x_1,\ldots,x_j,t])$ with $x_i\in X$.
For each choice of $x_1,\ldots,x_j$ the second equality shows that
$t\mapsto\pi([x_1,\ldots,x_j,t])$ is a homomorphism on $G$.
Since $G=\langle X\rangle$ and $\gamma_{j+1}(G)=[\gamma_j(G),G]$,
we obtain
\[
 \pi(\gamma_{j+1}(G))
   =\langle\pi([x_1,\ldots,x_{j+1}]):x_1,\ldots,x_{j+1}\in X\rangle .
\]
This proves the assertion for $j+1$.
\end{proof}

The following lemma is standard. For the convenience of the reader, we provide a proof here.
\begin{lemma}\label{le:centre}
Let $G$ be a finite $p$-group.
\begin{enumerate}
\renewcommand{\theenumi}{\roman{enumi}}
\renewcommand{\labelenumi}{\textup{(\theenumi)}}
\setlength{\itemsep}{0pt}
\setlength{\parsep}{0pt}
\item\label{fact:fixed} If $G\ne1$ and a pro-$p$ group $L$ acts
continuously on $G$, then $L$ fixes a nonidentity element.
\item\label{fact:centre} If $1\ne N\trianglelefteq G$, then $N\cap Z(G)\ne1$.
\item\label{fact:maximal} Every maximal subgroup of $G$ is normal in $G$
and has index $p$.
\end{enumerate}
\end{lemma}
\begin{proof}
To prove \textup{(\ref{fact:fixed})}, let $F$ be the subgroup of
fixed points of $L$ in $G$. Since the action is continuous, each
point stabilizer is open in $L$ and hence has $p$-power index.
Thus each orbit outside $F$ has size divisible by $p$, so
$|F|\equiv |G|\equiv0\pmod p$. Since $1\in F$, we have $|F|\ge p$.

Applying \textup{(\ref{fact:fixed})} to the conjugation action of $G$
on $N$ gives \textup{(\ref{fact:centre})}, since the subgroup of
fixed points is $N\cap Z(G)$.

We prove \textup{(\ref{fact:maximal})} by induction on $|G|$.
Let $M$ be a maximal subgroup of $G$ and put $Z=Z(G)$. Since
$G\ne1$, we have $Z\ne1$ by \textup{(\ref{fact:centre})}.
If $Z\le M$, then $M/Z$ is maximal in $G/Z$. By induction
$M/Z$ is normal in $G/Z$ and $[G/Z:M/Z]=p$. Thus $M$ is normal
in $G$ and $[G:M]=p$.

If $Z\not\le M$, then $G=MZ$ by maximality of $M$. Since $Z$
centralizes $M$, we have $M\trianglelefteq G$. By maximality of
$M$, the $p$-group $G/M$ has no proper nontrivial subgroup.
Hence $[G:M]=p$.
\end{proof}

Let us recall the following classical theorem in group theory.
\begin{threesubgroup}
Let $X,Y,Z$ be subgroups of a group $P$ and let $M\trianglelefteq P$.
If any two of $[X,Y,Z]$, $[Y,Z,X]$ and $[Z,X,Y]$ are contained in $M$,
then so is the third.
\end{threesubgroup}

The next two lemmas will be used both to bound centralizers and to
study the actions of finite normal closures. The estimate
\eqref{eq:weights} is a special case of Hall's inequality
\cite[p.~790, (12)--(14)]{Hall}. We include the proof for completeness.

\begin{lemma}\label{le:weights}
Let a group $L$ act on a group $V$, and put $V_i=[V,{}_i L]$ for
$i\ge0$. Then the $V_i$ form a descending series of $L$-invariant
subgroups. If each $V_i$ is normal in $V$, then
\begin{equation}\label{eq:weights}
 [V_i,\gamma_j(L)]\le V_{i+j}\qquad\text{for all }i\ge0\text{ and }j\ge1.
\end{equation}
If $L$ is a finite $p$-group and $V$ is an elementary abelian
$p$-group, then $V_{|L|}=1$.
\end{lemma}
\begin{proof}
Let $A$ be an $L$-invariant subgroup of $V$. For $a\in A$ and
$x,y\in L$ we have
\[
        [a,x]=a^{-1}a^x\in A,\qquad [a,x]^y=[a^y,x^y]\in[A,L].
\]
Thus $[A,L]$ is an $L$-invariant subgroup of $A$. Starting with
$V_0=V$ and taking $A=V_i$ in turn, we obtain the first assertion.

Suppose that each $V_i$ is normal in $V$. Since each $V_i$ is
$L$-invariant, it is normal in $V\rtimes L$. We prove
\eqref{eq:weights} by induction on $j$ for all $i\ge0$.
For $j=1$ we have $[V_i,L]=V_{i+1}$. Suppose that
\eqref{eq:weights} holds for some $j\ge1$ and all $i\ge0$.
Applying the induction hypothesis at $i$ and $i+1$, respectively,
we obtain
\[
 \begin{aligned}
 {}[V_i,\gamma_j(L),L]&\le [V_{i+j},L]=V_{i+j+1},\\
 {}[L,V_i,\gamma_j(L)]&=[V_{i+1},\gamma_j(L)]\le V_{i+j+1}.
 \end{aligned}
\]
The three subgroup lemma in $V\rtimes L$ modulo $V_{i+j+1}$ now gives
\[
 [V_i,\gamma_{j+1}(L)]=[\gamma_j(L),L,V_i]\le V_{i+j+1}.
\]
This proves \eqref{eq:weights} for $j+1$.

Suppose now that $L$ is a finite $p$-group and $V$ is an elementary
abelian $p$-group. Fix $v\in V$ and put $A=\langle v^L\rangle$.
The orbit $v^L$ has at most $|L|$ elements. Since $V$ is elementary
abelian, $A$ is finite and $|A|\le p^{|L|}$. Put $A_i=[A,{}_iL]$
for $i\ge0$. The group
$A\rtimes L$ is a finite $p$-group and hence nilpotent. Since
$A_i\le\gamma_{i+1}(A\rtimes L)$, we have $A_i=1$ for some $i$.
If $A_i=A_{i+1}$, then $A_k=A_i$ for every $k\ge i$. Thus
$[A_i:A_{i+1}]\ge p$ whenever $A_i\ne1$, so $A_{|L|}=1$.

For each $x\in L$ the map $u\mapsto[u,x]$ is a homomorphism on
$V$ since $V$ is abelian. It follows by induction on $i$ that
$V_i$ is generated by the elements $[v,x_1,\ldots,x_i]$ with
$v\in V$ and $x_1,\ldots,x_i\in L$. For $i=|L|$ each such
commutator lies in $[\langle v^L\rangle,{}_{|L|}L]=1$ by the
preceding paragraph. Hence $V_{|L|}=1$.
\end{proof}

In Lemma~\ref{le:weights}, if every inner automorphism of $V$ is
induced by an element of $L$, then the $L$-invariance of each $V_i$
implies that $V_i\trianglelefteq V$. This hypothesis holds in
particular when $V$ is abelian or when $V\trianglelefteq L$ and $L$
acts by conjugation. If $L=V$ acts by conjugation, then
$V_i=\gamma_{i+1}(V)$ for all $i\ge0$.

\begin{lemma}\label{le:binomial}
Let $x$ act on an elementary abelian $p$-group $V$ and let
$m=p^a$ with some $a\ge0$. Then for every $v\in V$,
\begin{equation}\label{eq:binomial}
 [v,{}_{m-1}x]=\prod_{k=0}^{m-1}v^{x^k},
 \qquad [v,{}_m x]=[v,x^m].
\end{equation}
\end{lemma}
\begin{proof}
Put $u_j=[v,{}_j x]$ for $j\ge0$. We first show by induction on
$j$ that
\[
        u_j=\prod_{k=0}^j
             (v^{x^k})^{(-1)^{j-k}\binom jk}.
\]
For $j=0$ the right-hand side is $v=u_0$. Suppose the formula
holds for $j$. Since $u_{j+1}=[u_j,x]=u_j^{-1}u_j^x$ and $V$ is
abelian, we may collect the factors in this product by their indices.
For $1\le k\le j$ the factor $v^{x^k}$ comes from the terms of
indices $k$ and $k-1$ in $u_j$, with combined exponent
\[
 (-1)^{j+1-k}\left(\binom jk+\binom j{k-1}\right)
       =(-1)^{j+1-k}\binom{j+1}k .
\]
The first and last exponents are $(-1)^{j+1}$ and $1$, respectively.
This proves the formula for $j+1$.

For $0<k<m$ the identity $k\binom mk=m\binom{m-1}{k-1}$ shows
that $p^a$ divides $k\binom mk$. Since $p^a$ does not divide $k$,
we have $p\mid\binom mk$. As $\binom mk=\binom{m-1}k+\binom{m-1}{k-1}$, we have
\[
       \binom{m-1}k\equiv-\binom{m-1}{k-1}\pmod p .
\]
Starting with $\binom{m-1}{m-1}=1$ and proceeding downwards, we
obtain $(-1)^{m-1-k}\binom{m-1}k\equiv1\pmod p$ for $0\le k<m$.
Since $V$ has exponent dividing $p$, we obtain
\[
       u_{m-1}=\prod_{k=0}^{m-1}v^{x^k},\qquad
       u_{m-1}^x=\prod_{k=1}^{m}v^{x^k}.
\]
Cancelling the common factors gives
$u_m=u_{m-1}^{-1}u_{m-1}^x=v^{-1}v^{x^m}=[v,x^m]$.
\end{proof}

\section{Separating sections and centralizing words}\label{sec:sections}

We first pass from a torsion profinite group to a quotient with
no nontrivial abelian normal subgroups. In the pro-$p$ case, we
can then separate points by conjugation on sections inside any
open normal subgroup. This freedom of choice will let us work in
neighbourhoods on which finitely many word equations hold.

\begin{lemma}\label{le:radical}
Every torsion profinite group $G$ has a largest closed normal subgroup
$R$ of finite exponent. The quotient $G/R$ has no nontrivial closed
normal subgroup of finite exponent and no nontrivial abelian
normal subgroup.
\end{lemma}
\begin{proof}
Let $\mathcal N$ be the family of closed normal subgroups of $G$ of
finite exponent. For $H,K\in\mathcal N$, the product $HK$ is normal
in $G$ and compact, being the continuous image of $H\times K$.
By Lemma~\ref{le:exponent},
$\exp(HK)\mid\exp H\cdot\exp K$, so $HK\in\mathcal N$.
Thus $\mathcal N$ is directed by inclusion, and
$D=\bigcup_{H\in\mathcal N}H$ is a normal subgroup of $G$.
Its closure $R=\overline D$ is also normal in $G$.

For each $e\ge1$ put
\[
                  R[e]=\{x\in R:x^e=1\}.
\]
Since $R$ is a torsion group and the power maps are continuous, these sets
form a countable closed cover of $R$. By the Baire category theorem
some $R[e]$ has nonempty interior relative to $R$. Since $D$ is dense
in $R$, there is $z\in D\cap\operatorname{int}_R(R[e])$. Choose
$U\op R$ such that $zU\subseteq R[e]$. Then $(uz)^e=1$ for all $u\in U$.

By the definition of $D$ there is $M\in\mathcal N$ with $z\in M$.
Let $\pi:G\to G/M$ be the quotient map. Since $\pi(z)=1$, for every
$u\in U$ we have
\[
               \pi(u^e)=\pi(u)^e=\pi(uz)^e=\pi((uz)^e)=1 .
\]
Hence $u^e\in M$. Put $d=[R:U]$ and $a=\exp M$. For every $x\in R$,
the order of $xU$ in $R/U$ divides $d$, so $x^d\in U$. It follows that
\[
       x^{de}=(x^d)^e\in M,\qquad x^{dea}=(x^{de})^a=1 .
\]
Thus $R\in\mathcal N$.

Finally, if $L/R$ is a closed normal subgroup of $G/R$ of finite
exponent, its inverse image $L$ is closed and normal in $G$.
By Lemma~\ref{le:exponent}, $L\in\mathcal N$, so
$L\le R$ and $L/R=1$.

If $A$ is an abelian normal subgroup of $G/R$, its closure is
abelian and normal by continuity of commutators and conjugation.
The Baire category argument for torsion compact abelian groups in
Section~\ref{sec:intro} gives $\exp\overline A<\infty$. Thus
$\overline A=1$.
\end{proof}

\begin{definition}\label{de:sections}
Let $G$ be a pro-$p$ group and $U\op G$. An \emph{elementary abelian
section below $U$} is an elementary abelian $p$-group $V=B_1/B_0$,
where $B_0$ and $B_1$ are closed normal subgroups of $G$ with
$B_0<B_1\le U$. Write $\mathcal S_G(U)$ for the family of these
sections. On each such $V$ the group $G$ acts by $(vB_0)^g=v^gB_0$.
The actions \emph{separate points of $G$} if
$\bigcap_{V\in\mathcal S_G(U)} C_G(V)=1$. Equivalently, for every
$1\ne g\in G$ there are $B_1/B_0\in\mathcal S_G(U)$ and $b\in B_1$
such that $[b,g]\notin B_0$.
\end{definition}

The section $V=B_1/B_0$ need not be finite. It is a closed normal
subgroup of $G/B_0$, and the action of $G$ on $V$ is induced by
conjugation in $G/B_0$. Thus the action is continuous and $C_G(V)$
is a closed normal subgroup of $G$.

The choice of $U$ will depend on a finite system of word equations.
We therefore need the conjugation actions on the sections in
$\mathcal S_G(U)$ to separate points of $G$ for every $U\op G$.

\begin{proposition}\label{pr:separate}
Let $G$ be a torsion pro-$p$ group with no nontrivial abelian
normal subgroup. For every $U\op G$, the conjugation actions on
the elementary abelian sections below $U$ separate points of $G$.
\end{proposition}
\begin{proof}
Fix $U\op G$ and put
\[
        K=\bigcap_{V\in\mathcal S_G(U)}C_G(V),\qquad H=K\cap U.
\]
Both $K$ and $H$ are closed normal subgroups of $G$. Suppose that
$[H,H]\ne1$. Since every element of $G$ has $p$-power order, we may
choose $x\in[H,H]$ of order $p$. Put $N=\cg{x^G}$ and
$D=\overline{[N,N]}$. Both $N$ and $D$ are closed normal subgroups
of $G$. Since $[H,H]\trianglelefteq G$ and $H$ is closed, we have
\[
          N\le\overline{[H,H]}\le H\le U.
\]

The images of the conjugates of $x$ in $N/D$ have order dividing
$p$ and generate a dense subgroup of $N/D$. Since $N/D$ is abelian, either $N/D$ is trivial or $N/D\in\mathcal S_G(U)$.
 In both cases $H$ centralizes
$N/D$ since $H\le K$, whence $[N,H]\le D$. 

Suppose that $D\ne1$. Among the proper subgroups of $D$ which are
open in $D$ and normal in $G$, choose $E$ to be maximal.
Such subgroups exist since $D\not\le O$ for some $O\op G$ and
$D\cap O$ then has the required properties. 

The group $G$ acts continuously by conjugation on the nontrivial
finite $p$-group $D/E$. Let $F/E$ be the subgroup of fixed points.
By Lemma~\ref{le:centre}(\ref{fact:fixed}), we have $E<F$. Since
$F/E$ is $G$-invariant, $F$ is normal in $G$. Also $F$ is open in
$D$ since it contains $E$. By the choice of $E$
we then have $F=D$. Thus $G$ centralizes $D/E$, so $[D,G]\le E$.

 Since $[N,H]\le D$, we have
\[
[N,H,H]\le[D,H]\le[D,G]\le E, \qquad [H,N,H]=[N,H,H]\le E.
\]
The three subgroup lemma implies $[H,H,N]\le E$.

For each $n\in N$ the map $h\mapsto[h,n]$ is continuous. Since
$N\le\overline{[H,H]}$ and $E$ is closed, we obtain
\[
       [N,N]\le[\overline{[H,H]},N]\le\overline{[H,H,N]}\le E.
\]
Thus $D=\overline{[N,N]}\le E<D$, a contradiction. It follows that
$D=1$ and $N$ is abelian. Since $1\ne x\in N$, this contradicts the
hypothesis. Thus $H$ is abelian and hence trivial by the same
hypothesis.
Now $K$ embeds in the finite $p$-group $G/U$. If $K\ne1$, its
centre is nontrivial by Lemma~\ref{le:centre}(\ref{fact:centre})
and is normal in $G$, again a contradiction.
\end{proof}

\subsection{Generic sequences and centralizers}\label{sec:generic}

\begin{definition}\label{de:groupword}
Let $G$ be a group, $L\le G$ and $J$ a finite or countably infinite
index set. A \emph{word with coefficients in $L$} in the variables
$\mathbf t=(t_i)_{i\in J}$ is a formal product
\[
 q(\mathbf t)=h_0t_{i_1}^{\varepsilon_1}h_1\cdots
                  t_{i_m}^{\varepsilon_m}h_m,
\]
where $m\ge0$, $h_0,\ldots,h_m\in L$, $i_1,\ldots,i_m\in J$ and
$\varepsilon_1,\ldots,\varepsilon_m\in\{1,-1\}$. If $h_0=\cdots=h_m=1$,
the word is \emph{coefficient-free}. For $\mathbf a=(a_i)_{i\in J}\in G^J$,
we obtain $q(\mathbf a)$ by replacing every occurrence of $t_i$
by $a_i$ and leaving the coefficients fixed
(see \cite[\S\S 1.2--1.3]{BMR}).
When $J=\{1,\ldots,k\}$, we call $q$ a \emph{word in $k$ variables}.
\end{definition}

Each variable may occur any number of times, including zero.
For example, $f(u)=u^2$ is a coefficient-free word in one variable.

\begin{lemma}\label{le:wordcosets}
Let $q$ be as in Definition~\ref{de:groupword} and let $N\trianglelefteq G$.
If $\mathbf a=(a_i),\mathbf b=(b_i)\in G^J$ satisfy $a_iN=b_iN$ for every
$i\in J$, then $q(\mathbf a)N=q(\mathbf b)N$.
\end{lemma}
\begin{proof}
This follows from the definition of a word and the normality of $N$.
\end{proof}

\Needspace{6\baselineskip}
\begin{definition}\label{de:generic}
Let $G$ be a profinite group, $L\le G$ and $J$ a finite or countably
infinite index set. Give $G^J$ the product topology. A tuple
$\mathbf a\in G^J$ is \emph{generic over $L$} if, for every word $q$
with coefficients in $L$ such that $q(\mathbf a)=1$, the equation
$q=1$ holds throughout a neighbourhood of $\mathbf a$ in $G^J$.
We call $\mathbf a$ \emph{generic} if it is generic over the trivial
subgroup, that is, if this condition holds for all coefficient-free
words.
\end{definition}

For each word $q$ with coefficients in $L$, the map $q\colon G^J\to G$
is continuous, so the solution set $Z(q)=\{\mathbf t\in G^J:q(\mathbf t)=1\}$
is closed. Thus $\mathbf a$ is generic over $L$ if and only if it lies
outside the boundary of $Z(q)$ for every such $q$. If $\mathbf a$ is
generic over $L$, then any finite system of such equations satisfied
by $\mathbf a$ holds on a common neighbourhood of $\mathbf a$, by
taking finite intersections.

\begin{lemma}\label{le:sequence}
Every infinite second-countable profinite group $G$ admits a generic
sequence $(x_i)_{i\ge1}$ with dense range in $G$ and $x_1\ne1$.
\end{lemma}
\begin{proof}
Let $L\le G$ and let $J$ be a finite or countably infinite index set.
If $L$ is countable, there are only countably many words with
coefficients in $L$, since $J$ is countable and each word has finite
length. As $Z(q)$ is closed, its boundary is closed and nowhere dense.
Thus the tuples generic over $L$ form a countable intersection
of dense open subsets of $G^J$.

Take $J=\mathbb N$ and $L=1$. For each member $W$ of a countable
base of nonempty open sets in $G$, the set of sequences $(x_i)_{i\ge1}$
with $x_i\in W$ for some $i$ is open and dense in $G^{\mathbb N}$.
Indeed, a nonempty
basic open set restricts only finitely many coordinates, so an
unrestricted coordinate can be chosen in $W$. The condition $x_1\ne1$
also defines a dense open set, since the infinite compact group $G$
has no isolated points. The Baire category theorem applied to the
compact Hausdorff space $G^{\mathbb N}$ gives a sequence satisfying
all these conditions.
\end{proof}

Fixing all but one variable of a word gives a word in one variable
with coefficients in $G$. We now relate a commutation identity on a
coset to the action on $V\in\mathcal S_G(U)$.

\begin{lemma}\label{le:coset}
Let $G$ be a pro-$p$ group, $U\op G$ and $y\in G$. Let $f$ be a
one-variable word with coefficients in $G$ such that $[t,f(t)]=1$
for $t\in yU$. Put $c=f(y)$. For any elementary abelian section
$V=B_1/B_0$ below $U$ and $u\in B_1$, write $\bar u=uB_0$. Then
\[
  d_u:=c^{-1}f(yu)\in B_1,\qquad [\bar u,c]=[\overline{d_u},y].
\]
In particular, $[V,c]\le[V,y]$. If $a\in G$ satisfies
$[y,a]=[f(yU),a]=1$, then $[V,c,a]=1$.
\end{lemma}
\begin{proof}
Since $u\in B_1\trianglelefteq G$, Lemma~\ref{le:wordcosets} gives
$f(yu)B_1=f(y)B_1=cB_1$, whence $d_u\in B_1$. As $u\in B_1\le U$,
the hypothesis implies that
\[
                 (yu)cd_u=cd_u(yu),\qquad yc=cy.
\]
Cancelling $yc$ on the left, one obtains $u^c d_u=d_u^y u$. Passing to
the abelian group $V$, we obtain $[\bar u,c]=[\overline{d_u},y]$.
As $\bar u$ ranges over $V$, we have $[V,c]\le[V,y]$.
Under the last hypothesis, $a$ centralizes both $d_u$ and $y$,
so it fixes $[\overline{d_u},y]$ for every $u$.
Then $a$ acts trivially on $[V,c]$, i.e., $[V,c,a]=1$.
\end{proof}

By Proposition~\ref{pr:separate}, every torsion pro-$p$ group
with no nontrivial abelian normal subgroup automatically satisfies
the separation hypothesis of the following lemma.

\begin{lemma}\label{le:centralizer}
Let $G$ be a locally finite pro-$p$ group. Suppose that for each
$U\op G$ the conjugation actions on the elementary abelian sections
below $U$ separate points of $G$. Let $(x_i)_{i\ge1}$ be a generic
sequence in $G$ and put $H=\langle x_i:i\ge1\rangle$. If $y=x_1\ne1$
has order $m$, then $m\ge3$ and $C_H(y)$ is nilpotent of class at
most $m-2$ and exponent $m$.
\end{lemma}
\begin{proof}
Write $\mathbf x=(x_i)_{i\ge1}$.
Let $K$ be a finitely generated subgroup of $C_H(y)$ containing $y$.
Since $G$ is locally finite, $K$ is finite. We shall show that
$\gamma_{m-1}(K)=1$ and that $h^m=1$ for every $h\in K$.

For each $h\in K$ choose a coefficient-free word $w_h$ in the
variables $\mathbf t=(t_1,t_2,\ldots)$ such that $w_h(\mathbf x)=h$.
Since $y=x_1$ and $K\le C_H(y)$, the finite system of equations
\[
             t_1^m=1,\qquad [t_1,w_h(\mathbf t)]=1\quad\text{for all }h\in K
\]
holds at $\mathbf x$. By Definition~\ref{de:generic}, these equations
hold throughout a neighbourhood of $\mathbf x$. Hence there exists
$U\op G$ such that, for all $u\in U$ and $h\in K$,
\[
        (yu)^m=1,\qquad [yu,w_h(yu,x_2,x_3,\ldots)]=1 .
\]

Fix $V=B_1/B_0\in\mathcal S_G(U)$ and write $\bar u=uB_0$ for
$u\in B_1$. For $u\in B_1\le U$, it follows from the first identity that
\[
       1=y^{-m}(yu)^m=u^{y^{m-1}}\cdots u^y u .
\]
Passing to $V$ and using Lemma~\ref{le:binomial}, since $m$
is a power of $p$, we obtain
\begin{equation}\label{eq:m-bar=1}
       [\bar u,{}_{m-1}y]=\prod_{k=0}^{m-1}\bar u^{y^k}=1 .
\end{equation}
For each $h\in K$, put $f_h(t)=w_h(t,x_2,x_3,\ldots)$. Then
$f_h(y)=h$ and $[yu,f_h(yu)]=1$ for every $u\in U$. By
Lemma~\ref{le:coset}, for any $h\in K$, 
\[
                   [V,h]\le [V,y].
\]

Put $A_i=\{[v,{}_i y]:v\in V\}$ for $i\ge0$. 
For $v_1, v_2\in V$, since $V$ is abelian, we have 
\[
[v_1,y][v_2^{-1},y]=v_1^{-1}v_1^yv_2(v_2^{-1})^y=v_1^{-1}v_2v_1^y(v_2^{-1})^y=[v_1v_2^{-1}, y].
\]
Thus, the map $v\mapsto [v, y]$ is a homomorphism. An inductive argument therefore shows that every $A_i$ is a subgroup.
We have $A_0=V$ and
$A_{m-1}=1$ by \eqref{eq:m-bar=1}. As $h\in K$ commutes with $y$, the identity
$[v,y,h]=[v,h,y]$ holds in $V$. Thus
\[
 [[v,{}_i y],h]=[[v,h],{}_i y]\in A_{i+1}.
\]
It follows by induction that $[V,{}_i K]\le A_i$. In particular
\[
 [V,\gamma_{m-1}(K)]\le[V,{}_{m-1}K]=1
\]
by Lemma~\ref{le:weights}. Also we have $[v,h^m]=[v,{}_m h]=1$
for every $h\in K$ and $v\in V$ by Lemma~\ref{le:binomial}.

The above arguments hold for every $V\in \mathcal S_G(U)$. So both $\gamma_{m-1}(K)$
and $\langle h^m:h\in K\rangle$ lie in
$\bigcap_{V\in\mathcal S_G(U)}C_G(V)=1$ by hypothesis.
If $m=2$, then $K=\gamma_1(K)=1$, contrary to $1\ne y\in K$.
Hence $m\ge3$.

The subgroups $K$ form a directed family with union $C_H(y)$, since
any finite subset of $C_H(y)$ generates such a subgroup together with
$y$. Thus $\gamma_j(C_H(y))=\bigcup_K\gamma_j(K)$ for every $j\ge1$.
Indeed, the case $j=1$ is immediate, and the induction step follows
because each product of commutators defining an element of
$\gamma_{j+1}(C_H(y))$ involves only finitely many factors.
Taking $j=m-1$ gives $\gamma_{m-1}(C_H(y))=1$. Also $h^m=1$ for
all $h\in C_H(y)$, and $|y|=m$, so $\exp C_H(y)=m$.
\end{proof}

\begin{corollary}\label{co:dense}
Let $G$ be an infinite second-countable locally finite pro-$p$ group
with no nontrivial abelian normal subgroup. There is a countable dense
set $X\subseteq G\setminus\{1\}$ such that for $H=\langle X\rangle$
and every $x\in X$, the centralizer $C_H(x)$ is nilpotent and
\[
   |x|\ge3,\qquad \exp C_H(x)=|x|,\qquad \cl C_H(x)\le |x|-2 .
\]
\end{corollary}
\begin{proof}
By Proposition~\ref{pr:separate} the required sections
separate points. By Lemma~\ref{le:sequence} choose a generic
sequence $(x_i)_{i\ge1}$ with dense range. Since $G$ has no isolated
points, $X=\{x_i:i\ge1\}\setminus\{1\}$ is dense in $G$. For each
$x_i\in X$, interchanging coordinates $1$ and $i$ preserves genericity
and the subgroup $H=\langle X\rangle$. Apply Lemma~\ref{le:centralizer}
to the resulting sequence.
\end{proof}

\subsection{Centralizing words and commutator estimates}\label{sec:gain}

For the construction below, we need only the nilpotency of $C_H(y)$
in Lemma~\ref{le:centralizer}. This allows us to choose a finite
subgroup $H_0\le H$ containing $y$ for which
$C_H(H_0)$ has least possible nilpotency class. Adjoining finitely
many elements of $H$ to $H_0$ leaves this class unchanged. We use
this observation to construct a word whose values commute pairwise
on a product of cosets.

\begin{definition}\label{de:word}
Let $G$ be a profinite group, $U\op G$, $k\ge1$ and
$\mathbf z=(z_1,\ldots,z_k)\in G^k$. Put
$\Omega=\mathbf zU^k=\prod_{i=1}^k z_iU$.
A word $w$ in $k$ variables with coefficients in $G$ is
\emph{centralizing on $\Omega$} if
\[
 [w(\mathbf t),w(\mathbf t')]=1,\qquad [w(\mathbf t),t_i]=1
\]
for all $\mathbf t=(t_1,\ldots,t_k)\in\Omega$, $\mathbf t'\in\Omega$
and $1\le i\le k$.
\end{definition}

The following is immediate and we omit the proof.

\begin{lemma}\label{le:cent}
Let $G$, $U$, $k$, $\mathbf z$ and $\Omega$ be as in
Definition~\ref{de:word}, and let $w$ be centralizing on $\Omega$.
\begin{itemize}
 \item[(i)] Suppose $k\ge2$ and $1\le j\le k$. The word $w_j$ in
 $k-1$ variables obtained by fixing the $j$th coordinate at any
 element of $z_jU$ is centralizing on $\prod_{i\ne j}z_iU$.
 \item[(ii)] If $w'$ is also centralizing on $\Omega$ and
 $[w(\mathbf t),w'(\mathbf t')]=1$ for all $\mathbf t,\mathbf t'\in\Omega$,
 then $ww'$ is centralizing on $\Omega$. In particular, every power of $w$
 is centralizing on $\Omega$ as well.
\end{itemize}
\end{lemma}

\begin{proposition}\label{pr:word}
Let a generic sequence $\mathbf x=(x_i)_{i\ge1}$ in a locally finite
pro-$p$ group $G$ generate a dense subgroup $H$. Suppose $y=x_1\ne1$
and $C_H(y)$ is nilpotent. Then there exist a triple
$\mathbf z=(z_1,z_2,z_3)$ with $z_i\in\{x_j:j\ge1\}$ for $1\le i\le3$,
a subgroup $U\op G$ and a word $w$ with coefficients in $H$ such
that $w$ is centralizing on $\mathbf zU^3$ and $|w(\mathbf z)|=p$.
\end{proposition}
\begin{proof}
Consider the finite subgroups $H_0$ of $H$ containing $y$. This family
contains $\langle y\rangle$. For every such $H_0$ the inclusion $C_H(H_0)\le C_H(y)$
and the nilpotence of $C_H(y)$ give a finite bound on the
class of $C_H(H_0)$. Since $H_0$ is a nontrivial finite $p$-group,
Lemma~\ref{le:centre}(\ref{fact:centre}) gives $1\ne Z(H_0)\le C_H(H_0)$, so this
class is positive. Choose $H_0$
for which $b:=\cl C_H(H_0)$ is minimal.

For each $h\in H_0$ choose a coefficient-free word $w_h$ in
the variables $\mathbf u=(u_j)_{j\ge1}$ such that $w_h(\mathbf x)=h$.
Since $H_0$ is finite and each word has finite length, there is
$n\ge1$ such that only $u_1,\ldots,u_n$ occur in the words $w_h$.
Set $\mathbf z=(z_1,z_2,z_3)$ with $z_i=x_{n+i}$ for $1\le i\le3$.
By local finiteness the subgroup
\[
                   H_1=\langle H_0,z_1,z_2,z_3\rangle\le H
\]
is finite. It contains $y$, so $\cl C_H(H_1)\ge b$ by minimality.
The reverse inequality follows from $C_H(H_1)\le C_H(H_0)$.

Since $\gamma_{b+1}(C_H(H_1))=1$, Lemma~\ref{le:comm} shows
that $\gamma_b(C_H(H_1))$ is generated by elements of the form
\[
                  [c_1,\ldots,c_b],
\]
where $c_1,\ldots,c_b\in C_H(H_1)$ and $[c_1]=c_1$ if $b=1$.
Since $\gamma_b(C_H(H_1))\ne1$,
some element $t=[c_1,\ldots,c_b]$ of this form is nontrivial.
Write $|t|=p^a$ and put $s=t^{p^{a-1}}$, so that $|s|=p$.

For each $1\le\nu\le b$ choose a coefficient-free word $q_\nu$
in the variables $\mathbf u$ with $q_\nu(\mathbf x)=c_\nu$.
To vary only the coordinates $n+1,n+2,n+3$ of $\mathbf x$,
define $\sigma\colon G^3\to G^{\mathbb N}$ by
\[
   \sigma(\mathbf t)=(x_1,\ldots,x_n,t_1,t_2,t_3,x_{n+4},\ldots)
\]
for all $\mathbf t=(t_1,t_2,t_3)\in G^3$.
In $q_\nu(\sigma(\mathbf t))$ the variable $u_{n+i}$ is replaced by
$t_i$ for $1\le i\le3$, and every other $u_j$ by $x_j\in H$.
We thus obtain a word $w$ in three variables with coefficients in $H$
by putting
\[
   w(\mathbf t)=
   \bigl[q_1(\sigma(\mathbf t)),\ldots,q_b(\sigma(\mathbf t))\bigr]^{p^{a-1}}.
\]
Since $\sigma(\mathbf z)=\mathbf x$ and $q_\nu(\mathbf x)=c_\nu$,
\[
   w(\mathbf z)=
   \bigl[q_1(\mathbf x),\ldots,q_b(\mathbf x)\bigr]^{p^{a-1}}
   =[c_1,\ldots,c_b]^{p^{a-1}}=s.
\]

It remains to choose $U\op G$ so that $w$ is centralizing on $\Omega=\mathbf zU^3$. For this purpose we return to the
coefficient-free words $q_\nu$ and $w_h$ in the full sequence of
variables. Since $c_\nu\in C_H(H_1)$ and
$H_1=\langle H_0,z_1,z_2,z_3\rangle$, for each $1\le\nu\le b$ we have
\[
 \begin{aligned}
   \bigl[q_\nu(\mathbf x),w_h(\mathbf x)\bigr]&=[c_\nu,h]=1
        &&\text{for all }h\in H_0,\\
   \bigl[q_\nu(\mathbf x),x_{n+i}\bigr]&=[c_\nu,z_i]=1
        &&\text{for all }1\le i\le3.
 \end{aligned}
\]
Replacing $\mathbf x$ by $\mathbf u$ in the two left-hand sides
gives coefficient-free words whose values at $\mathbf x$ are $1$.
By hypothesis, $\mathbf x$ is generic over the
trivial subgroup, so each word is identically $1$ on an open
neighbourhood of $\mathbf x$ in $G^{\mathbb N}$. Since $H_0$ is finite,
there are only finitely many such words. Intersecting these neighbourhoods
gives an open neighbourhood $D$ of $\mathbf x$ such that, for every
$\mathbf u = (u_i)\in D$,
\[
   [q_\nu(\mathbf u),w_h(\mathbf u)]=1,\qquad
   [q_\nu(\mathbf u),u_{n+i}]=1
\]
for all $1\le\nu\le b$, $h\in H_0$ and $1\le i\le3$.

Since $\sigma$ is continuous and $\sigma(\mathbf z)=\mathbf x$,
the set $\sigma^{-1}(D)$ is an open neighbourhood of $\mathbf z$ in
$G^3$. The sets $U^3$ with $U\op G$ form a neighbourhood base at the
identity of $G^3$. We may therefore choose $U\op G$ such that
\[
   \Omega=z_1U\times z_2U\times z_3U
   \subseteq\sigma^{-1}(D).
\]
Since $\sigma$ leaves the first $n$ coordinates fixed, we have
$w_h(\sigma(\mathbf t))=h$. Hence for every $\mathbf t=(t_1,t_2,t_3)\in\Omega$,
substitution of $\mathbf u=\sigma(\mathbf t)$ gives
\[
   [q_\nu(\sigma(\mathbf t)),h]=1,\qquad
   [q_\nu(\sigma(\mathbf t)),t_i]=1
\]
for all $1\le\nu\le b$, $h\in H_0$ and $1\le i\le3$.
Thus $w(\mathbf t)$ centralizes $H_0$ and $t_1,t_2,t_3$.

If $\mathbf t\in\Omega\cap H^3$, then $q_\nu(\sigma(\mathbf t))\in C_H(H_0)$
for every $\nu$. Hence $w(\mathbf t)\in\gamma_b(C_H(H_0))$, which is central
in $C_H(H_0)$ since $[\gamma_b(C_H(H_0)),C_H(H_0)]=\gamma_{b+1}(C_H(H_0))=1$.
It follows that the continuous map
$(\mathbf t,\mathbf t')\mapsto[w(\mathbf t),w(\mathbf t')]$
is identically $1$ on $(\Omega\cap H^3)^2$. This subset is dense in
$\Omega\times\Omega$ since $H$ is dense in $G$ and $\Omega$ is open.
The identity therefore holds on all of $\Omega\times\Omega$.
\end{proof}

We next construct a word $w$ in two variables with
$w(z_1U\times z_2U)\subseteq U$. The normal closure of $w(z_1,z_2)$
then lies in $U$, so right multiplication by any of its elements
preserves both cosets.

\begin{corollary}\label{co:inside}
Let $G$ be a locally finite pro-$p$ group with no nontrivial abelian
normal subgroup. Suppose that a generic sequence $(x_i)_{i\ge1}$
in $G$ generates a dense subgroup $H$, that $x_1\ne1$ and that
$C_H(x_1)$ is nilpotent. Then there exist $U\op G$, elements
$z_1,z_2\in\{x_i:i\ge1\}$ and a word $w$ in two variables with
coefficients in $H$ such that, for $\Omega=z_1U\times z_2U$,
\[
 w\text{ is centralizing on }\Omega,\qquad
 w(\Omega)\subseteq U,\qquad |w(z_1,z_2)|=p .
\]
\end{corollary}
\begin{proof}
Let $W$, $(z_1,z_2,z_3)$ and $U$ be the word, triple and open
normal subgroup obtained in Proposition~\ref{pr:word}.
Since $C_G(U)$ centralizes every elementary abelian section below
$U$, Proposition~\ref{pr:separate} gives
\[
             C_G(U)\le\bigcap_{V\in\mathcal S_G(U)}C_G(V)=1.
\]

The function $t\mapsto W(z_1,z_2,t)$ on $z_3U$ cannot be constant.
Indeed, its value $r$ at $z_3$ is nontrivial. 
Since $W$ is centralizing on $z_1U\times z_2U\times z_3U$, if the function were constant, then $r$ would centralize $z_3U$ and hence $U$, a contradiction.
By continuity and density we can
choose $h\in H\cap z_3U$ with $W(z_1,z_2,h)\ne W(z_1,z_2,z_3)$.
Put
\[
 w_0(t_1,t_2)=W(t_1,t_2,h)\,W(t_1,t_2,z_3)^{-1}.
\]
Since $h\in z_3U$, Lemma~\ref{le:wordcosets} gives
$W(t_1,t_2,h)U=W(t_1,t_2,z_3)U$ for all $t_1,t_2\in G$.
Thus the range of $w_0$ is contained in $U$. Write
$|w_0(z_1,z_2)|=p^b$ with $b\ge1$ and put $w=w_0^{p^{b-1}}$.
The values of both specializations of $W$ on $\Omega$ belong to
the same pairwise commuting set $W(z_1U\times z_2U\times z_3U)$.
Thus $w_0$ and $w$ are centralizing on $\Omega$ by Lemma~\ref{le:cent}.
\end{proof}

For $g\in U$, each of $(z_1g,z_2)$ and $(z_1,z_2g)$ agrees with
$(z_1,z_2)$ at one of the two indices. Multiplying both coordinates
on the right by $g$ preserves the quotient, since
$(z_1g)(z_2g)^{-1}=z_1z_2^{-1}$. The following lemma covers both cases.

\begin{lemma}\label{le:zero}
Let $G$ be a pro-$p$ group, $U\op G$, $k\ge1$ and $\mathbf z=(z_i)\in G^k$.
Suppose a word $w$ with coefficients in $G$ is centralizing on
$\Omega=\prod_{i=1}^k z_iU$. Let $\mathbf t=(t_i)\in\Omega$. If
$t_i=z_i$ for some $i$, or $t_it_j^{-1}=z_iz_j^{-1}$ for some
$i\ne j$, then on every elementary abelian section $V$ below $U$,
\[
                [V,w(\mathbf z),w(\mathbf t)]=1 .
\]
\end{lemma}
\begin{proof}
In the first case set $y=z_i$ and put
$f(x)=w(z_1,\ldots,z_{i-1},x,z_{i+1},\ldots,z_k)$.
In the second case set $y=z_i z_j^{-1}$ and put
$f(x)=w(z_1,\ldots,z_{i-1},xz_j,z_{i+1},\ldots,z_k)$.
In both cases the tuple belongs to $\Omega$ for $x\in yU$ since
$U$ is normal.
In the second case $f(x)$ centralizes both $xz_j$ and $z_j$, hence
also $x$. Thus in both cases $f(y)=w(\mathbf z)$ and $[x,f(x)]=1$
for all $x\in yU$. Now $y=t_i$ in the first case and $y=t_it_j^{-1}$
in the second. Hence $w(\mathbf t)$ centralizes $y$.
Since $f(yU)\subseteq w(\Omega)$ and the elements of $w(\Omega)$
commute pairwise, $w(\mathbf t)$ also centralizes $f(yU)$.
The assertion now follows from Lemma~\ref{le:coset} with $a=w(\mathbf t)$.
\end{proof}

\begin{lemma}\label{le:mixed}
Let $A,B$ be normal subgroups of a group $K$ and let $w$ be a word
in two variables with coefficients in $K$. For $z_1,z_2\in K$,
$g_1\in A$ and $g_2\in B$, put
\[
 \begin{array}{ll}
 s=w(z_1,z_2), & s_1=w(z_1g_1,z_2),\\
 s_2=w(z_1,z_2g_2), & s_{12}=w(z_1g_1,z_2g_2).
 \end{array}
\]
Then $s_1^{-1}s_{12}s_2^{-1}s\in[A,B]$.
\end{lemma}
\begin{proof}
Since $A$ and $B$ are normal in $K$, so is $[A,B]$. It suffices to
prove that $s_1^{-1}s_{12}$ and $s^{-1}s_2$ have the same image in
$K/[A,B]$. Passing to this quotient and retaining the same notation
for the images of the subgroups, elements and coefficients, we may
assume that $[A,B]=1$.

Let $\Delta\colon K\to K\times K$ be the diagonal embedding given by
$\Delta(x)=(x,x)$ and put
\[
              H=\langle\Delta(K),(1,g_1)\rangle\le K\times K.
\]
For $b\in B$ and $x\in K$ we have
\[
 \Delta(b)^{\Delta(x)}=\Delta(b^x)\in\Delta(B),\qquad
 \Delta(b)^{(1,g_1)}=(b,b^{g_1})=\Delta(b),
\]
since $B\trianglelefteq K$ and $g_1\in A$ centralizes $B$.
Thus $\Delta(K)$ normalizes $\Delta(B)$ and $(1,g_1)$ centralizes
$\Delta(B)$. Hence $\Delta(B)\trianglelefteq H$.

Let $w_\Delta$ be the word obtained from $w$ by replacing each
coefficient $c\in K$ by $\Delta(c)$. Put
$u=\Delta(z_1)(1,g_1)=(z_1,z_1g_1)\in H$. Since multiplication
and inversion in $K\times K$ are coordinatewise, for every $x\in K$
we have
\[
 w_\Delta(u,\Delta(x))=\bigl(w(z_1,x),w(z_1g_1,x)\bigr).
\]
Taking $x=z_2$ and $x=z_2g_2$ in turn, we obtain
\[
 w_\Delta(u,\Delta(z_2))=(s,s_1),\qquad
 w_\Delta(u,\Delta(z_2g_2))=(s_2,s_{12}).
\]

Since $\Delta(z_2g_2)=\Delta(z_2)\Delta(g_2)$ with
$\Delta(g_2)\in\Delta(B)$, Lemma~\ref{le:wordcosets} applied to
$w_\Delta$ in $H$ with $N=\Delta(B)$ gives
$(s_2,s_{12})\Delta(B)=(s,s_1)\Delta(B)$. Consequently,
\[
 (s^{-1}s_2,s_1^{-1}s_{12})=(s,s_1)^{-1}(s_2,s_{12})\in\Delta(B).
\]
Equality of the two coordinates gives $s_1^{-1}s_{12}=s^{-1}s_2$,
as required.
\end{proof}

\begin{proposition}\label{pr:gain}
Let $G$ be a pro-$p$ group, $U\op G$ and $z_1,z_2\in G$.
Let $w$ be a word with coefficients in $G$ centralizing on
$z_1U\times z_2U$, and put $s=w(z_1,z_2)$. Let $K\le G$ contain
$z_1,z_2$ and all coefficients of $w$. Suppose $S\trianglelefteq K$
and $s\in S\le U$. For an elementary abelian section $V$ below
$U$ put $V_i=[V,{}_iS]$. Then for every $a\in s^K$, $i\ge0$,
$j\ge1$ and $g\in\gamma_j(S)$,
\begin{equation}\label{eq:gain}
 [V,a,a]=1,\qquad
 [V_i,a,g,a]\le V_{i+3j+1}\le V_{i+j+3}.
\end{equation}
\end{proposition}
\begin{proof}
Since $S\trianglelefteq K$, the subgroups $V_i$ and $\gamma_j(S)$ are
$K$-invariant. It therefore suffices to prove \eqref{eq:gain} for
$a=s$, since conjugation by $k\in K$ sends $s$ to $s^k$ and
permutes the elements of $\gamma_j(S)$.

Fix $j\ge1$ and $g\in\gamma_j(S)$. Let $s_1,s_2,s_{12}$ be as in
Lemma~\ref{le:mixed} with $g_1=g_2=g$.
Since $g\in S\le U$, the pairs $(z_1, z_2), (z_1g, z_2), (z_1, z_2g), (z_1g, z_2g)$ all belong to
$z_1U\times z_2U$. The pairs defining $s_1$ and $s_2$ each agree
with $(z_1,z_2)$ in one coordinate, and
$(z_1g)(z_2g)^{-1}=z_1z_2^{-1}$. Thus Lemma~\ref{le:zero} shows
that $s,s_1,s_2,s_{12}$ all centralize $A:=[V,s]$. In particular,
$[V,s,s]=1$.

Let $t\in\{s_1,s_2,s_{12}\}$. Then $[A, t]=1$. Since $w$ is centralizing, there is
$z\in\{z_1,z_2\}$ such that $[t,zg]=1$. Also $[s,z]=1$, so
$A^z=[V^z,s^z]=A$. It follows that
\[
 [A^g,t]=[A^{zg},t^{zg}]=[A,t]^{zg}=1.
\]
Since $[V,s,g]=[A,g]\le\langle A,A^g\rangle$ and $t$ centralizes
both $A$ and $A^g$, we obtain
\begin{equation}\label{eq:nonempty}
 [V,s,g,t]=1\qquad\text{for all }t\in\{s_1,s_2,s_{12}\}.
\end{equation}

Applying Lemma~\ref{le:mixed} with both normal subgroups equal to
$\gamma_j(S)$ and using \eqref{eq:weights} for the conjugation
action of $S$ on itself with indices $j-1$ and $j$, we obtain
\[
 h:=s_1^{-1}s_{12}s_2^{-1}s
   \in[\gamma_j(S),\gamma_j(S)]\le\gamma_{2j}(S).
\]
By \eqref{eq:nonempty}, $s_1^{-1}s_{12}s_2^{-1}$ centralizes $[V,s,g]$,
so $v^h=v^s$ for every $v\in[V,s,g]$. For each $i\ge0$,
by \eqref{eq:weights} we have
\[
 [V_i,s,g]\le[V_{i+1},\gamma_j(S)]\le V_{i+j+1}.
\]
Since $[V_i,s,g]\le[V,s,g]$, another application of \eqref{eq:weights} yields
\[
 [V_i,s,g,s]=[V_i,s,g,h]
 \le [V_{i+j+1},\gamma_{2j}(S)]\le V_{i+3j+1}.
\]
Finally, $V_{i+3j+1}\le V_{i+j+3}$ since $j\ge1$ and the series
is descending.
\end{proof}

\section{Strong sandwich groups and stabilization}\label{sec:stabilization}

In our application of Proposition~\ref{pr:gain}, the group $S$
is generated by $d$ elements of $s^K$. We seek a bound, in terms
of $d$ alone, on the index at which the series $V_i=[V,{}_iS]$
stabilizes. The proof of Theorem~\ref{th:bound} is inspired by the
associative ring version of the sandwich theorem of Zel'manov and
Kostrikin \cite[Theorem~2]{ZK}.

Let $S=\langle a_1,\ldots,a_d\rangle$, $V$ and $V_i$ be as in
Theorem~\ref{th:bound}. For each $r\ge1$, it follows from
\eqref{eq:layers} that $V_r/V_{r+1}$ is generated by the images
of the commutators
\[
                         [v,a_{i_1},\ldots,a_{i_r}]
\]
with $v\in V$ and $1\le i_1,\ldots,i_r\le d$.
For each $vV_1$ we shall represent these images by commutators of
length $r+1$ in a group generated by a strong sandwich set of at
most $d+1$ automorphisms. A bound on its nilpotency class in terms
of $d$ alone will then give $V_r=V_{r+1}$ for some $r=r(d)$.
A related argument using graded Lie rings to prove stabilization
of commutator series appears in the work of Crosby and Traustason
\cite[\S2]{CT} on right $n$-Engel subgroups and of Traustason
\cite[p.~145]{Traustason} on right Engel subgroups of compact groups.

Following Hadjievangelou and Traustason \cite{HT}, we call a subset
$X$ of a group a \emph{strong sandwich set} if, for all $x,y,z\in X$
and $g,h\in\langle X\rangle$,
\[
 \cl\langle x,y^g\rangle\le2,\qquad
 \cl\langle x,y^g,z^h\rangle\le3.
\]
The elements $x,y,z$ need not be distinct. A group generated by
such a set is called a \emph{strong sandwich group}. By the theorem
of Hadjievangelou and Traustason \cite[Theorem~1.1]{HT}, every
finitely generated strong sandwich group is nilpotent. We shall
use the following uniform consequence of their theorem.

\begin{lemma}\label{le:uniform}
For each integer $k\ge1$ there is an integer $c(k)\ge1$ such that
every group generated by a strong sandwich set of at most $k$
elements has nilpotency class at most $c(k)$.
\end{lemma}
\begin{proof}
Suppose otherwise. For each $n\ge1$ choose a group $G_n$ of class
at least $n$ generated by a strong sandwich set
$\{x_{n,1},\ldots,x_{n,k}\}$, repeating generators if necessary.
For each $1\le i\le k$ put $x_i=(x_{n,i})_{n\ge1}$ and let
\[
 H=\langle x_1,\ldots,x_k\rangle\le\prod_{n\ge1}G_n.
\]
For each $n$ the coordinate projection $\pi_n\colon H\to G_n$ is
surjective. Let $x,y,z\in\{x_1,\ldots,x_k\}$ and $g,h\in H$. Put
$B=\langle x,y^g\rangle$ and $C=\langle x,y^g,z^h\rangle$. Then
\[
 \pi_n(\gamma_3(B))=\gamma_3(\pi_n(B))=1,\qquad
 \pi_n(\gamma_4(C))=\gamma_4(\pi_n(C))=1
\]
for every $n$. Since $\bigcap_{n\ge1}\ker\pi_n=1$, we have
$\gamma_3(B)=\gamma_4(C)=1$. Thus $\{x_1,\ldots,x_k\}$ is a strong
sandwich set. By \cite[Theorem~1.1]{HT}, $H$ is nilpotent. Hence
$n\le\cl G_n\le\cl H$ for every $n$, a contradiction.
\end{proof}

\Needspace{13\baselineskip}
Let $A$ be an abelian group written additively. We write
endomorphisms of $A$ on the right, so that $u(XY)=(uX)Y$ for
$u\in A$, and denote the identity endomorphism by $1$.
The next lemma relates the sandwich identities to strong sandwich
sets in $\operatorname{Aut}(A)$.

\begin{lemma}\label{le:automorphisms}
Let $\mathcal M$ be an additive subgroup of $\operatorname{End}(A)$
such that $UV-VU\in\mathcal M$ for all $U,V\in\mathcal M$.
Let $\mathcal X\subseteq\mathcal M$ and suppose that
\[
             X^2=XUX=0\qquad\text{for all }X\in\mathcal X\text{ and }U\in\mathcal M.
\]
Then $\{1+X:X\in\mathcal X\}$ is a strong sandwich set in
$\operatorname{Aut}(A)$.
\end{lemma}
\begin{proof}
Since $X^2=0$, we have $(1+X)^{-1}=1-X$ for each $X\in\mathcal X$.
Put $H=\langle 1+X:X\in\mathcal X\rangle$. For $U\in\mathcal M$,
\[
 (1\mp X)U(1\pm X)=U\pm(UX-XU)-XUX=U\pm(UX-XU)\in\mathcal M.
\]
It follows that $h^{-1}\mathcal M h=\mathcal M$ for every $h\in H$.
For $X\in\mathcal X$ and $h\in H$, write $(1+X)^h=1+B$, where
$B=h^{-1}Xh\in\mathcal M$. Then $B^2=h^{-1}X^2h=0$ and
\[
               BUB=h^{-1}X(hUh^{-1})Xh=0\qquad\text{for all }U\in\mathcal M.
\]

Let $x=1+B$, $y=1+C$ and $z=1+D$ be any three conjugates in $H$
of elements of the form $1+X$ with $X\in\mathcal X$.
Put $P=BC-CB\in\mathcal M$. Since $B^2=C^2=BCB=CBC=0$, we obtain
\begin{equation}\label{eq:autcomm}
 \begin{aligned}
 {}[x,y]&=(1-B)(1-C)(1+B)(1+C)\\
        &=(1-B-C+BC)(1+B)(1+C)\\
        &=(1-C+BC-CB)(1+C)=1+BC-CB=1+P.
 \end{aligned}
\end{equation}
The same identities imply $BP=PB=CP=PC=0$. Hence $[x,y]$
commutes with both $x$ and $y$, so $\cl\langle x,y\rangle\le2$.

We next prove that $[x,y,z]$ centralizes $x,y,z$. Since $CD-DC$
and $BD-DB$ belong to $\mathcal M$, we have
\[
                   B(CD-DC)B=0,\qquad C(BD-DB)C=0.
\]
Using $BDB=CDC=0$ in addition, we obtain
\[
 \begin{aligned}
 BDP&=BDBC-BDCB=-BDCB=-BCDB=-PDB,\\
 CDP&=CDBC-CDCB=CDBC=CBDC=-PDC.
 \end{aligned}
\]
As $BP=CP=0$, we have
\[
             PDP=B(CDP)-C(BDP)=-BPDC+CPDB=0.
\]
Also $P^2=B(CP)-C(BP)=0$. Since $P\in\mathcal M$, we have $DPD=0$.
Repeating the calculation in \eqref{eq:autcomm} with $P,D$ in
place of $B,C$, we obtain
\[
          [x,y,z]=[1+P,1+D]=1+Q,\qquad Q=PD-DP.
\]
It follows that
\[
 \begin{aligned}
 BQ&=-BDP=PDB=QB,\\
 CQ&=-CDP=PDC=QC,\\
 DQ&=QD=0.
 \end{aligned}
\]
Put $K=\langle x,y,z\rangle$. The preceding equalities give
$[x,y,z]\in Z(K)$. Since $[x,y]$ centralizes $x$ and $y$,
its image in $K/Z(K)$ is central. The same holds for $[y,z]$
and $[z,x]$ by permuting $x,y,z$. Hence $K/Z(K)$ has class at
most $2$, so $\gamma_3(K)\le Z(K)$ and $\gamma_4(K)=1$.
\end{proof}

Let $S=\langle a_1,\ldots,a_d\rangle$ act on an abelian group $V$.
Put $V_i=[V,{}_iS]$. We say that the series $(V_i)_{i\ge0}$
\emph{stabilizes at $r$} if $V_r=V_{r+1}$ and that it
\emph{terminates} if $V_i=1$ for some $i$. Both $S$ and $V$ may
be infinite.

Put $W_i=V_i/V_{i+1}$ for $i\ge0$ and $W=\bigoplus_{i\ge0}W_i$.
We write $V$ multiplicatively and the groups $W_i$ and $W$ additively.
For $j\ge1$ and $t\in\gamma_j(S)$ define $D_{t,j}$ on $W$ by
\[
 (vV_{i+1})D_{t,j}=[v,t]V_{i+j+1}\in W_{i+j}\qquad\text{for all }v\in V_i.
\]
Indeed, $v\mapsto[v,t]$ is a homomorphism on $V$ since $V$ is abelian,
and \eqref{eq:weights} implies
\[
           [V_i,t]\le V_{i+j},\qquad [V_{i+1},t]\le V_{i+j+1}.
\]
Thus $D_{t,j}$ is a well-defined endomorphism of $W$. We refer to
$j$ as the weight assigned to $t$ and write $D_s=D_{s,1}$ for $s\in S$.

For $s,t\in S$ and $v\in V_i$ we have $[v,s,t]\in V_{i+2}$, whence
\[
 [v,st]=[v,t][v,s]^t=[v,t][v,s][v,s,t]
           \equiv[v,t][v,s]\pmod{V_{i+2}}.
\]
It follows that $D_{st}=D_s+D_t$. Since $V_{i+1}=[V_i,S]$ and
$S=\langle a_1,\ldots,a_d\rangle$, we obtain
\[
        W_{i+1}=\sum_{s\in S}W_iD_s=\sum_{\ell=1}^d W_iD_{a_\ell}.
\]
Induction on $k$ now yields
\begin{equation}\label{eq:layers}
 W_k=\sum_{1\le i_1,\ldots,i_k\le d}
                  W_0D_{a_{i_1}}\cdots D_{a_{i_k}}\qquad\text{for all }k\ge1.
\end{equation}

Let $m,n\ge1$, $x\in\gamma_m(S)$ and $y\in\gamma_n(S)$. Applying
\eqref{eq:weights} to the conjugation action of $S$ on itself,
we have $[x,y]\in\gamma_{m+n}(S)$. We claim that
\begin{equation}\label{eq:degree}
      D_{x,m}D_{y,n}-D_{y,n}D_{x,m}=D_{[x,y],m+n}.
\end{equation}
Let $v\in V_i$. Since $S$ acts on the right and $V$ is abelian, we have
\[
 \begin{aligned}
 {}[v,x,y]&=[v,x]^{-1}[v,x]^y
   =(v^{-1}v^x)^{-1}(v^{-1}v^x)^y
   =v(v^x)^{-1}(v^y)^{-1}v^{xy},\\
 {}[v,y,x]&=v(v^y)^{-1}(v^x)^{-1}v^{yx}
   =v(v^x)^{-1}(v^y)^{-1}v^{yx}.
 \end{aligned}
\]
Using $xy=yx[x,y]$, we obtain
\[
 [v,x,y]\,[v,y,x]^{-1}
   =(v^{yx})^{-1}v^{xy}
   =(v^{yx})^{-1}(v^{yx})^{[x,y]}
   =[v^{yx},[x,y]].
\]
Since $v^{yx}v^{-1}=[v,yx]\in V_{i+1}$, by another application of
\eqref{eq:weights}, 
\[
 [v^{yx},[x,y]]\,[v,[x,y]]^{-1}
   =[[v,yx],[x,y]]\in[V_{i+1},\gamma_{m+n}(S)]\le V_{i+m+n+1}.
\]
The two sides of \eqref{eq:degree} therefore agree on $vV_{i+1}$
for every $i\ge0$ and $v\in V_i$.

\Needspace{12\baselineskip}
\begin{theorem}\label{th:bound}
For every integer $d\ge1$ there is an integer $r=r(d)\ge2$ with
the following property. Let $S=\langle a_1,\ldots,a_d\rangle$
act on an abelian group $V$ and put $V_i=[V,{}_iS]$. Suppose that
for each $a\in\{a_1,\ldots,a_d\}$,
\begin{equation}\label{eq:generators}
 [V_i,a,a]\le V_{i+3},\qquad [V_i,a,t,a]\le V_{i+j+3}
\end{equation}
for all $i\ge0$, $j\ge1$ and $t\in\gamma_j(S)$. Then
\[
 V_r=V_{r+1}=\bigcap_{i\ge0}V_i .
\]
If $V_i=1$ for some $i$, then $V_r=1$ and $[V,\gamma_r(S)]=1$.
One may take $r=\max\{2,c(d+1)\}$ with $c(d+1)$ as in
Lemma~\ref{le:uniform}.
\end{theorem}
\begin{proof}
Use the notation introduced above. Let $a\in\{a_1,\ldots,a_d\}$,
$j\ge1$ and $t\in\gamma_j(S)$. For $v\in V_i$, by \eqref{eq:generators}
we have
\[
 \begin{aligned}
 (vV_{i+1})D_a^2&=[v,a,a]V_{i+3}=0\quad\text{in }W_{i+2},\\
 (vV_{i+1})D_aD_{t,j}D_a&=[v,a,t,a]V_{i+j+3}=0\quad\text{in }W_{i+j+2}.
 \end{aligned}
\]
Thus $D_a^2=D_aD_{t,j}D_a=0$ on $W$.

By \eqref{eq:layers} it suffices to show that
$wD_{a_{i_1}}\cdots D_{a_{i_r}}=0$ for every $w\in W_0$.
To express these elements as group commutators, put
$A=\mathbb Z\oplus W$ and extend each $D_{t,j}$ to $A$ by
letting it vanish on $\mathbb Z$. For $u\in W$ define
$T_u\in\operatorname{End}(A)$ by
\[
           (n,w)T_u=(0,nu)\qquad\text{for all }n\in\mathbb Z\text{ and }w\in W.
\]
For $D=D_{t,j}$ and $u,v\in W$ we have
\begin{equation}\label{eq:translation}
             DT_u=0,\qquad T_uT_v=0,\qquad T_uD=T_{uD}.
\end{equation}
Indeed, $D$ and $T_u$ have image in $0\oplus W$ and each $T_v$
vanishes on $0\oplus W$, so $DT_u=T_uT_v=0$. Also $(n,w)T_uD=(0,nuD)=(n,w)T_{uD}$.
In particular,
\[
 (1+T_u)(1+T_v)=1+T_u+T_v=1+T_{u+v},\qquad (1,0)(1+T_u)=(1,u).
\]
Taking $v=-u$ gives $(1+T_u)^{-1}=1-T_u$. Thus $u\mapsto 1+T_u$
embeds the additive group $W$ in $\operatorname{Aut}(A)$.

Let $\mathcal M$ be the additive subgroup of $\operatorname{End}(A)$
generated by all $D_{t,j}$ with $j\ge1$ and $t\in\gamma_j(S)$,
together with all $T_u$ with $u\in W$. By \eqref{eq:degree} and
\eqref{eq:translation}, $XY-YX\in\mathcal M$ for all $X,Y\in\mathcal M$.
Since $D_aD_{t,j}D_a=0$ and $D_aT_u=0$ for any $u\in W$, we have
$D_a\mathcal M D_a=0$. Also $T_u^2=0$ and $T_u\mathcal M T_u=0$ since
$\mathcal M T_u=0$.

Put $\mathcal X=\{D_{a_1},\ldots,D_{a_d}\}\cup\{T_u:u\in W\}$.
By Lemma~\ref{le:automorphisms}, $\{1+X:X\in\mathcal X\}$ is a
strong sandwich set in $\operatorname{Aut}(A)$. Fix $w\in W_0$ and put
\[
         H_w=\langle 1+T_w,1+D_{a_1},\ldots,1+D_{a_d}\rangle
                 \le\operatorname{Aut}(A).
\]
It follows from Lemma~\ref{le:uniform} that $\cl H_w\le c(d+1)$.

For $u\in W$ and $a\in\{a_1,\ldots,a_d\}$, by \eqref{eq:autcomm}
and \eqref{eq:translation},
\[
             [1+T_u,1+D_a]=1+T_uD_a-D_aT_u=1+T_{uD_a}.
\]
Taking $r=\max\{2,c(d+1)\}$ and applying this identity successively,
we obtain
\[
 [1+T_w,1+D_{a_{i_1}},\ldots,1+D_{a_{i_r}}]
   =1+T_{wD_{a_{i_1}}\cdots D_{a_{i_r}}}\in\gamma_{r+1}(H_w)=1.
\]
By injectivity of $W$ into $\operatorname{Aut}(A)$, $wD_{a_{i_1}}\cdots D_{a_{i_r}}=0$. This holds for
every $w\in W_0$ and every choice of $i_1,\ldots,i_r$. Hence
$W_r=0$ by \eqref{eq:layers}, that is, $V_r=V_{r+1}$.

Since $V_{i+1}=[V_i,S]$, we have $V_i=V_r$ for all $i\ge r$.
The series is descending, so $\bigcap_{i\ge0}V_i=V_r$.
If $V_i=1$ for some $i$, it follows that $V_r=1$ and
\eqref{eq:weights} gives $[V,\gamma_r(S)]\le V_r=1$.
\end{proof}

\Needspace{12\baselineskip}
\section{The pro-\texorpdfstring{$p$}{p} case}\label{sec:finish}
\begin{proof}[Proof of Proposition~\ref{pr:pro-p}]
\phantomsection\label{proof:pro-p}%
Suppose that $P$ is a locally finite pro-$p$ group of infinite
exponent. For each $n\ge1$ choose $b_n\in P$ with
$b_n^{p^n}\ne1$. Since the open normal subgroups of $P$ have
trivial intersection, there is $O_n\op P$ with
$b_n^{p^n}\notin O_n$. Let $Q$ be the image of the diagonal map
\[
 P\longrightarrow\prod_{n\ge1}P/O_n,\qquad
 x\longmapsto(xO_n)_{n\ge1}.
\]
Then $Q$ is a second-countable locally finite pro-$p$ group. The $n$th
coordinate of the image of $b_n$ has order greater than $p^n$,
so $\exp Q=\infty$.

Let $R$ be the largest closed normal subgroup of $Q$ of finite
exponent, given by Lemma~\ref{le:radical}, and put $G=Q/R$.
Then $G$ is also a second-countable locally finite pro-$p$ group.  If $G$ had finite exponent, Lemma~\ref{le:exponent}
would give $\exp Q<\infty$. Hence $\exp G=\infty$.
By Lemma~\ref{le:radical}, $G$ has no nontrivial closed normal
subgroup of finite exponent and no nontrivial abelian normal
subgroup. By Proposition~\ref{pr:separate}, for each $U\op G$
the actions on the sections in $\mathcal S_G(U)$ separate
points of $G$.

Since $G$ is infinite and second-countable, by Lemma~\ref{le:sequence}, we fix a generic sequence $\mathbf x=(x_i)_{i\ge1}$ with dense range in $G$
and $x_1\ne1$. Put $H=\langle x_i:i\ge1\rangle$. According to Lemma~\ref{le:centralizer}, $C_H(x_1)$ is nilpotent.
By Corollary~\ref{co:inside} there are $U\op G$, elements $z_1,z_2\in H$
and a word $w$ with coefficients in $H$ centralizing on
$z_1U\times z_2U$ such that
\[
 s=w(z_1,z_2)\in U,\qquad |s|=p .
\]

Put $N=\cg{s^G}$. We shall prove that $N$ has finite exponent.
For each $e\ge1$ put
\[
                  N[e]=\{x\in N:x^e=1\}.
\]
Since every element of $N$ has finite order, these closed sets cover $N$.
By compactness and the Baire category theorem some $N[e]$ has nonempty
interior relative to $N$. Since $\langle s^G\rangle$ is dense in
$N$, there exists $z\in\langle s^G\rangle\cap\operatorname{int}_N(N[e])$.
Choose $O\op G$ such that $N\cap Oz\subseteq N[e]$. Put $N_0=N\cap O$.
Then $N_0$ is normal in $G$ and open in $N$. Since $z\in N$, we have
$N_0z=N\cap Oz$, whence
\begin{equation}\label{eq:cosetpower}
                     (uz)^e=1\qquad\text{for all }u\in N_0.
\end{equation}

Write $z$ as a product of conjugates of $s$ and their inverses.
Let $F$ be the subgroup generated by $s,z_1,z_2$, the coefficients
of $w$ and the conjugating elements in this expression for $z$.
Local finiteness gives $|F|<\infty$, and the choice of the
conjugating elements gives $z\in\langle s^F\rangle$.
Put $q=|F|$. By Lemma~\ref{le:orders} there is an integer $d$
bounding the orders of all finite $p$-groups generated by at most
$q+1$ elements and of exponent dividing $qe$. Choose $r=r(d)$
as in Theorem~\ref{th:bound} and let $m$ be the least power of $p$
with $m\ge r$.

Fix $u\in N_0$ and put
\[
                 K=\langle F,u\rangle,\qquad S=\langle s^K\rangle.
\]
Then $K$ is a finite $p$-group, $S\trianglelefteq K$ and
$z\in\langle s^F\rangle\le S$. Since $u\in N_0\trianglelefteq G$,
we have $KN_0=FN_0$. Thus
\[
 K/(K\cap N_0)\cong KN_0/N_0=FN_0/N_0\cong F/(F\cap N_0).
\]
In particular, $[K:K\cap N_0]$ divides $q$, so $k^q\in N_0$ for
every $k\in K$. Let $\pi\colon K\to K/S$ be the quotient map.
By \eqref{eq:cosetpower} and $\pi(z)=1$,
\[
       \pi(k)^{qe}=\pi(k^qz)^e=\pi((k^qz)^e)=1
       \qquad\text{for all }k\in K.
\]
Hence $\exp(K/S)\mid qe$. Since $\pi(F)\cup\{\pi(u)\}$ generates
$K/S$ and has at most $q+1$ elements, the choice of $d$ implies that
$[K:S]\le d$.

Put $b=[K:S]$ and let $k_1,\ldots,k_b$ represent the left cosets
of $S$ in $K$. We claim that
\[
                        S=\langle s^{k_1},\ldots,s^{k_b}\rangle.
\]
Otherwise these conjugates lie in a maximal subgroup $M$ of $S$.
Since $S$ is a finite $p$-group, $M\trianglelefteq S$ by
Lemma~\ref{le:centre}(\ref{fact:maximal}). For every $k\in K$
there are $i$ and $t\in S$ such that $k=k_i t$. It follows that
$s^k=(s^{k_i})^t\in M$. Thus $S=\langle s^K\rangle\le M$, a
contradiction. Repeating the last conjugate if $b<d$, we obtain
generators $a_1,\ldots,a_d$ of $S$ in $s^K$.

Let $V\in\mathcal S_G(U)$ and put $V_i=[V,{}_iS]$. Since $s\in U$
and $U\trianglelefteq G$, we have $S\le U$. Also $K$ contains
$z_1,z_2$ and all the coefficients of $w$. Proposition~\ref{pr:gain}
therefore implies
\[
 [V_i,a,a]\le[V,a,a]=1,\qquad
 [V_i,a,g,a]\le V_{i+3j+1}\le V_{i+j+3}
\]
for every $a\in\{a_1,\ldots,a_d\}$, $i\ge0$, $j\ge1$ and
$g\in\gamma_j(S)$. Thus \eqref{eq:generators} holds. Since $S$ is a
finite $p$-group, Lemma~\ref{le:weights} gives $V_{|S|}=1$ for every
$V\in\mathcal S_G(U)$. Theorem~\ref{th:bound} now yields $V_r=1$.
For every $a\in S$ and $v\in V$, by
\eqref{eq:binomial} we have
\[
                [v,a^m]=[v,{}_m a]=1
\]
since $m\ge r$. Hence
\[
               a^m\in\bigcap_{V\in\mathcal S_G(U)} C_G(V)=1
\]
by Proposition~\ref{pr:separate}. This proves $\exp S\mid m$.

Finally, \eqref{eq:cosetpower} implies
$\pi(u^e)=\pi((uz)^e)=1$, so $u^e\in S$ and $u^{em}=1$.
The integers $e$ and $m$ were fixed independently of $u\in N_0$.
Consequently $\exp N_0\mid em$. Since $N/N_0$ is finite,
by Lemma~\ref{le:exponent}, $\exp N<\infty$. This contradicts
the choice of $G$, since $N$ is a closed normal subgroup of $G$
containing $s\ne1$.
\end{proof}

\Needspace{22\baselineskip}
\section*{AI declaration}
OpenAI's ChatGPT (6 and 6.2 Astra) generated the first version of
this paper~\cite{PYv1}, including the original proof of
Theorem~\ref{th:main}, with minimal human input. We posted it on
arXiv after a preliminary check. By then we had already begun
drafting the present version. From the original proof we retain the
reduction to a quotient (Lemma~\ref{le:radical}), separation by
elementary abelian sections (Proposition~\ref{pr:separate}), and
the use of a generic sequence to bound the nilpotency class of a
centralizer (Lemmas~\ref{le:sequence}--\ref{le:centralizer}).
We also adapt its choice of a centralizer of minimal nilpotency
class (Proposition~\ref{pr:word}) and its construction of $K$ and
$S$ (Section~\ref{sec:finish}).

In seeking to simplify the proof, we developed a different argument
through extensive exchanges with ChatGPT (6, 6.2, and 6.3 Astra).
Both the authors and the models contributed substantially to the
construction of centralizing words (Proposition~\ref{pr:word} and
Corollary~\ref{co:inside}), the commutator estimates
(Proposition~\ref{pr:gain}), and the use of strong sandwich groups
to prove uniform stabilization of the commutator series
(Theorem~\ref{th:bound}).

We also used ChatGPT to draft and edit the text, check individual
arguments, and locate and verify references. We have carefully
checked the proofs and revised the manuscript. We take full
responsibility for its contents, including the accuracy and
integrity of the citations.

\clearpage
\phantomsection

\end{document}